\documentclass[11pt]{amsart}
\usepackage[utf8]{inputenc}
\usepackage[T1]{fontenc}
\usepackage{amsmath,amssymb,amsthm}
\usepackage{booktabs}
\usepackage{hyperref}
\usepackage[margin=1in]{geometry}
\usepackage{tikz}
\usetikzlibrary{arrows.meta}

\newtheorem{theorem}{Theorem}
\newtheorem{proposition}[theorem]{Proposition}
\newtheorem{lemma}[theorem]{Lemma}
\newtheorem{corollary}[theorem]{Corollary}
\newtheorem*{corollary*}{Corollary}
\theoremstyle{definition}
\newtheorem{definition}[theorem]{Definition}
\newtheorem{remark}[theorem]{Remark}

\newcommand{\imp}{\rightarrow}
\newcommand{\impG}{\rightarrow^{G}}
\newcommand{\impE}{\rightarrow^{e}}
\newcommand{\N}{\mathbb{N}}
\newcommand{\lean}[1]{\texttt{#1}}

\title[Tautologies, the liar, and powers of two]{Tautologies, the liar, and powers of two\\ in a Goldbach-type {\L}ukasiewicz matrix}
\author{Mirko \v{C}ubrilo}
\address{University of Zagreb, Zagreb, Croatia}
\address{University North, Vara\v{z}din, Croatia}
\email{mirko.cubrilo@foi.hr}

\begin{document}

\begin{abstract}
In \emph{{\L}ukasiewicz's Logics and Prime Numbers} A.~S.~Karpenko characterises primes,
prime powers, even and odd numbers by finite logical matrices of {\L}ukasiewicz type, and
in the closing section outlines an ``algebra-logical approach'' to Goldbach's conjecture: a
matrix whose tautologies should exist exactly for even numbers that are sums of two primes.
He leaves the sufficiency direction open, noting that it meets ``serious
difficulties''. We answer the question. Under its literal reading the proposed matrix has a
tautology iff $n$ is even or $n$ has at most two prime factors counted with multiplicity
($\Omega(n)\le2$), and under the natural reading it has a tautology
\emph{if and only if $n$ is a power of~$2$}. Neither reading sees Goldbach pairs.
The obstruction for $n\neq 2^k$ is an invariant set of multiples that avoids the
``liar'' value $n/2$, the fixed point of {\L}ukasiewicz negation; for $n=2^k$ an explicit
tautology reaches the liar by repeated doubling. For the family of matrices with an
arbitrary predicate $P$ in place of ``both prime'' we give an exact criterion: a tautology
exists iff $P$ designates an antidiagonal pair in every level of multiples $2^v e$ ($n=2^v
m$, $e\mid m$, $m/e\ge3$), equivalently one local condition for each prime divisor of $n$,
so no property of odd numbers can be detected. The blindness
concerns validity only: for even $n\ge8$, a single one-variable formula $\tau$, the same for
all $n$, is satisfiable in the $n$-th matrix iff $n$ is a sum of two distinct primes. In reduced
products of the matrices this gives a ladder of filters (direct product: Goldbach with distinct primes;
Fr\'echet filter: the same for all sufficiently large $n$; ultrafilters: $C\notin U$ for the exceptional set
$C$), while no reduced product over a filter whose members are all infinite (in particular
over any non-principal ultrafilter) has any tautology, because tautologies of the $n$-th
matrix need depth at least $\log_2 n-2$. On the level of clones
the Goldbach matrix is quasiprimal iff $n$ is a power of $2$, and for $n=2^k$ it is
term-equivalent both to the matrix with no designated pairs and to the {\L}ukasiewicz chain.
So Goldbach pairs are not a property of the clone. The main theorems are
formalised in Lean~4 with Mathlib. Finite computations (cross-checked in ErgoAI) and the
cited analytic density theorem are identified separately.
\end{abstract}

\maketitle

\section{Introduction}

Finn's theorem~\cite{Finn} states that the clone of functions of the $(n{+}1)$-valued
{\L}ukasiewicz logic $\text{\L}_{n+1}$ is precomplete in the Post logic $P_{n+1}$ iff $n$ is
prime. Building on it, Karpenko~\cite{Karpenko} constructs matrices
$\mathfrak{M}_{n+1}=\langle V_{n+1},\sim,\imp^{\ast},\{n\}\rangle$,
$V_{n+1}=\{0,1,\dots,n\}$, $\sim x=n-x$, whose sets of tautologies are non-empty exactly
when $n$ belongs to a prescribed class: primes, prime powers, even numbers, odd numbers
(\cite[Ch.~VI--VII]{Karpenko}).

The even-number matrix $\mathfrak M^{e}_{n+1}$ (\cite[\S VII.3]{Karpenko}) uses the trivial
fact that an even number splits as a sum of two numbers of equal parity. In \S VII.5
Karpenko proposes to replace that fact by the Goldbach decomposition: restrict the clauses
(ii) and (iv) of $\impE$ to non-primes, ``otherwise $x\impG y=n$''. He writes that the
necessity condition is very easily proven, whereas an analogue of sufficiency meets
``serious difficulties'' and a ``trade-off'' would be needed.

This note settles the question.

\begin{itemize}
\item Under the \emph{literal} reading the restriction only replaces values by the designated
value $n$. The matrix has a tautology iff $n$ is even or $\Omega(n)\le2$
(Theorem~\ref{thm:literal}). It detects a multiplicative property of $n$ itself, not
Goldbach pairs, and the ``easy necessity'' fails already at $n=3$.
\item Under the \emph{natural} reading ($x\imp\sim x$ is designated only when $x$ and $\sim x$
are both prime) we prove:
\end{itemize}

\begin{theorem}[\lean{Karpenko.tautology\_iff\_pow\_two}]\label{thm:main}
For $n\ge 3$ the natural Goldbach matrix $\mathfrak M^{G}_{n+1}$ has a tautology if and only
if $n=2^k$ for some $k$. Neither direction uses any property of prime numbers.
\end{theorem}

Thus the matrix does not see Goldbach pairs; it sees whether the \emph{liar}
$n/2$ (the fixed point $x=\sim x$, the value of the Liar sentence in {\L}ukasiewicz's
logic) can be reached. This is a purely $2$-adic condition.

Theorem~\ref{thm:main} is a special case of an exact criterion for the whole family
$\mathfrak M_{n+1}(P)$ in which ``both prime'' is replaced by an arbitrary predicate $P$
(Theorem~\ref{thm:exact}, Corollary~\ref{cor:local}): a tautology exists iff $P$ satisfies one
local condition for each prime divisor of $n$. The criterion is the main result of the note.
Karpenko's characterisation of even numbers is another special case. The criterion also
shows that no property of pairs of odd numbers can be detected by validity
(Theorem~\ref{thm:barrier}).

The second theme is the contrast between validity and satisfiability:
\begin{center}
\begin{tabular}{lll}
\toprule
 & finite matrices & reduced products\\
\midrule
validity & blind to odd pairs (Thms~\ref{thm:barrier}, \ref{thm:exact}) &
  disappears (Thm~\ref{thm:depth}, Cor.~\ref{cor:noreduced})\\
satisfiability & one formula $\tau$ sees Goldbach pairs (Thm~\ref{thm:tau}) &
  survives, ladder of filters (Thm~\ref{thm:ladder})\\
\bottomrule
\end{tabular}
\end{center}
Karpenko asked whether validity can express Goldbach. It cannot, while satisfiability of a
single fixed formula expresses exactly the version with distinct primes. That equivalence is a
reformulation of the conjecture, not progress towards it. Its interest lies in the contrast:
the same matrices whose tautologies see only $2$-adic data have a formula whose
satisfiability sees exactly the Goldbach pairs.

\subsection*{AI Declaration}
I used AI tools extensively in this work, and I describe their roles here.
Throughout the research my principal collaborator was Claude (Anthropic; model
Claude Opus~5.5, used through Claude Code). Under my direction it wrote and ran the
exploratory computations (Python, ErgoAI), formulated conjectures from the
computational data, constructed the proofs, wrote the Lean~4 formalisation of
Section~\ref{sec:formal}, and drafted the text.
In the audit phase ChatGPT (OpenAI; model GPT-6.2) joined the work as an independent
reviewer. It carried out a mathematical and semantic audit of a previous version of
this paper, including independent finite re-computations. The corrections that
followed from this audit are listed in the change log of the accompanying
repository, and the non-uniformity corollary after Corollary~\ref{cor:noreduced}
was its suggestion.
The choice of Karpenko's problem as the starting point, the direction of the
research, the selection of literature and the conceptual framing are my own. Every
principal theorem is machine-checked in Lean~4 (Section~\ref{sec:formal}). I have
checked the paper and take full responsibility for its content.

\section{The matrices}

Throughout, $x\imp y$ denotes {\L}ukasiewicz implication on $V_{n+1}$:
$x\imp y=n$ if $x\le y$ and $x\imp y=n-x+y$ otherwise.

\begin{definition}[Karpenko, \S VII.3, p.~107]
For $x,y\in V_{n+1}$,
\[
x\impE y=
\begin{cases}
x, & 0<x<y<n,\ x+y<n, \quad\text{(i)}\\
x, & 0<x<y<n,\ x+y=n,\ x\not\equiv y \pmod 2, \quad\text{(ii)}\\
y, & 0<x<y<n,\ x+y>n, \quad\text{(iii)}\\
y, & 0<x=y<n,\ x+y\ne n, \quad\text{(iv)}\\
x\imp y, & \text{otherwise.}\quad\text{(v)}
\end{cases}
\]
\end{definition}

Karpenko proves (\cite[Thm.~4]{Karpenko}) that $\mathfrak M^e_{n+1}$ has a tautology iff $n$
is even; the key is Lemma~$1^e$: for even $n$ and $x<\sim x$ one has $x\impE\sim x=n$,
because clause (ii) cannot apply.

\begin{definition}[two readings of \S VII.5]
\emph{Literal:} $x\impG_{\mathrm{lit}}y$ agrees with $x\impE y$ except that in clauses (ii) and
(iv) the value is $n$ whenever $x$ or $y$ is prime. This transcribes \cite[p.~110]{Karpenko}:
``The items (ii) and (iv) in the definition of $x\impE y$ must be restricted: $x$ and $y$ are not
prime numbers. Otherwise $x\impE y=n$. Let's denote the function so defined by $x\impG y$.''

\emph{Natural:} $x\impG y$ agrees with $x\impE y$ except in the situation
$0<x<y<n$, $x+y=n$, where
\[
x\impG y=\begin{cases} n,& x\equiv y\pmod 2\text{ and $x,y$ both prime},\\ x,&\text{otherwise.}\end{cases}
\]
\end{definition}

The natural reading is ours; it is not stated in \cite{Karpenko}. It is the one that makes the
analogue of Lemma~$1^e$ read ``$x\impG\sim x=n$ iff $\{x,\sim x\}$ is a Goldbach pair''.
Definition~2, the formula $U$ and Lemma~$1^e$ agree verbatim with \cite[p.~107]{Karpenko}. The
book prints ``$0<x<y<n\ u\ x+y<n$'' in clause (i), a misprint for ``and''. Formulas are built from one
binary connective $\imp$ and negation $\sim$; a formula $\varphi$ is a \emph{tautology} of
$\mathfrak M_{n+1}$ if it takes the value $n$ under every valuation.

\begin{theorem}[literal reading; \lean{Literal.lit\_taut\_iff}]\label{thm:literal}
For $n\ge3$ the literal matrix $\mathfrak M^{G,\mathrm{lit}}_{n+1}$ has a tautology if and
only if $n$ is even or $\Omega(n)\le2$, where $\Omega(n)$ is the number of prime factors of
$n$ counted with multiplicity.
\end{theorem}

The proof is given in Section~\ref{sec:literal}, after the one-generator lemma it uses. So the
literal matrix does not distinguish Goldbach numbers: every even $n$ has a tautology. The
``easy necessity'' fails, since $n=3$ has one too. What the literal matrix detects among odd
$n$ is whether $n$ is a prime, a product of two primes or a square of a prime. Karpenko's formula
$U=\sim((x\imp y)\imp\sim(x\imp y))\imp(\sim(x\imp y)\imp(x\imp y))$ from the proof of
\cite[Thm.~4]{Karpenko} is a tautology for every even $n\le64$ and for $n=3$, but not for the
other odd $n$ in this range, so it does not witness Theorem~\ref{thm:literal} in general.

\section{Proof of Theorem~\ref{thm:main}}

\subsection{No tautology when \texorpdfstring{$n$}{n} has an odd factor}

\begin{theorem}[\lean{Karpenko.no\_tautology}]\label{thm:obstruction}
Let $n=dm$ with $d\ge1$, $m$ odd, $m\ge3$, and put
$S=\{x: 0<x<n,\ d\mid x\}$. Then $S$ is closed under $\sim$ and $\impG$. Consequently
$\mathfrak M^{G}_{n+1}$ has no tautology.
\end{theorem}

\begin{proof}
Clearly $d\mid n$, so $x\in S\Rightarrow n-x\in S$.

\emph{The liar is not in $S$.} If $x=dk\in S$ and $2x=n$, then $2dk=dm$, so $m=2k$ is
even, a contradiction. Hence $x+x\neq n$ for $x\in S$.

Let $x,y\in S$. If $x<y$, clauses (i)--(iii) return $x$ or $y$, except possibly the
designated value in the Goldbach case $x+y=n$, $x\equiv y\pmod 2$, $x,y$ prime. That case is
impossible: if $d=1$ then $n=m$ is odd while $x+y$ is even; if $d\ge2$ then $d\mid x$
with $x$ prime forces $d=x$, and likewise $d=y$, contradicting $x<y$. If $x=y$, then
$x+y\neq n$, so clause (iv) returns $y$. If $x>y$, clause (v) returns
$n-x+y$, which lies in $(0,n)$ and is divisible by $d$.

Finally, $d\in S$ because $d<dm$. Evaluating any formula with all variables set to $d$
stays in $S$, hence never equals $n$.
\end{proof}

Every $n\ge3$ that is not a power of $2$ has an odd divisor $m\ge3$, so
Theorem~\ref{thm:obstruction} gives one direction of Theorem~\ref{thm:main}
(\lean{Karpenko.no\_tautology\_of\_odd\_dvd}).

\subsection{An explicit tautology for \texorpdfstring{$n=2^k$}{n = 2\textasciicircum k}}

Let $g(x)=\sim x\imp x$ and $g^{(j)}$ its $j$-fold iterate.

\begin{lemma}[\lean{gv\_zero, gv\_n, gv\_half, gv\_small, gv\_big}]\label{lem:g}
In $\mathfrak M^{G}_{n+1}$, $n\ge1$:
$g(0)=0$; $g(n)=n$; $g(n/2)=n$ (the liar); $g(x)=2x$ for $0<x<n/2$; and
$g(x)\in\{n-x,\ n\}$ for $n/2<x<n$.
\end{lemma}

\begin{proof}
Direct case analysis. For $0<x<n/2$ we have $\sim x>x$, so clause (v) gives
$n-(n-x)+x=2x$. For $x=n/2$, $\sim x=x$ and $x+x=n$, so (iv) does not apply and (v) gives
$n$. For $n/2<x<n$, $0<\sim x<x$ and $\sim x+x=n$, the Goldbach clause, which yields
$\sim x$ or $n$.
\end{proof}

\begin{theorem}[\lean{Karpenko.tautology\_pow\_two}]
For $n=2^k$, $k\ge1$, the formula
$\;g^{(2k)}(x)\imp g^{(2k)}(x)\;$ is a tautology of $\mathfrak M^G_{n+1}$.
\end{theorem}

\begin{proof}
Write $Q_j(y)$ for ``$y=n$, or $2^j\mid y$ and $0<y<n$''. We claim $Q_j(y)$ implies
$Q_{j+1}(g(g(y)))$ for $j<k$. If $y=n$ this is $g(n)=n$. Otherwise use
Lemma~\ref{lem:g}: if $y=n/2$ we reach $n$; if $y<n/2$ then $g(y)=2y$ is divisible by
$2^{j+1}$, and one further step preserves $Q_{j+1}$ (doubling, reflecting $z\mapsto n-z$
with $2^{j+1}\mid n$, or jumping to $n$); if $y>n/2$ then $g(y)=n$ or
$g(y)=n-y<n/2$, and then $g(n-y)=2(n-y)$ is divisible by $2^{j+1}$.

For $0<x\le n$, $Q_0(x)$ holds, so $Q_k(g^{(2k)}(x))$ holds. As no $y$ with $0<y<2^k$ is
divisible by $2^k$, $g^{(2k)}(x)=n$. Also $g^{(2k)}(0)=0$. Finally $0\imp 0=n\imp n=n$.
\end{proof}

The $2$-adic valuation grows at least every second step until the liar $n/2$ is hit. When
$n$ has an odd factor the doubling dynamics cycles inside the invariant set of
Theorem~\ref{thm:obstruction}, which avoids the liar. The same formula is a tautology
also in the matrix where no number is regarded as prime, indeed for every predicate in place of
``both prime'' (Theorem~\ref{thm:barrier}(1) below), so Goldbach pairs play no role.

\section{A barrier: blindness to pairs of odd numbers}

The proofs of Section~3 use primality only to exclude designated pairs from the sets of
multiples. This leads to a statement about a whole family of matrices.

\begin{definition}
For a predicate $P$ on pairs of numbers let $\mathfrak M_{n+1}(P)$ be the matrix with
$\sim x=n-x$ and the implication $\imp^{P}$ that agrees with $\impE$ except that for
$0<x<y<n$, $x+y=n$,
\[
x\imp^{P}y=\begin{cases} n,& x\equiv y\pmod 2\text{ and }P(x,y),\\ x,&\text{otherwise.}\end{cases}
\]
\end{definition}

For $P=$``both prime'' this is $\mathfrak M^{G}_{n+1}$ (\lean{Barrier.impP\_prime}, a
definitional equality). For $P\equiv$ true it is Karpenko's even-number matrix
$\mathfrak M^{e}_{n+1}$, which has tautologies for every even $n$.

\begin{theorem}[\lean{Barrier.tautP\_pow\_two}, \lean{Barrier.no\_tautP},
\lean{Barrier.odd\_pair\_blind}]\label{thm:barrier}
\
\begin{enumerate}
\item If $n=2^k$, then $\mathfrak M_{n+1}(P)$ has a tautology for every $P$, namely
$g^{(2k)}(x)\imp g^{(2k)}(x)$.
\item If $n=dm$ with $d\ge1$, $m$ odd, $m\ge3$, and $P$ designates no pair of multiples of
$d$, then $\mathfrak M_{n+1}(P)$ has no tautology.
\item Consequently, if every pair designated by $P$ consists of odd numbers, then for
$n\ge3$: $\mathfrak M_{n+1}(P)$ has a tautology iff $n$ is a power of $2$.
\end{enumerate}
\end{theorem}

The proofs are those of Section~3 with ``prime'' replaced by $P$. In part (3), when
$n=2^v m$ is not a power of $2$, take $d=2^v$. If $v\ge1$, multiples of $d$ are even and
hence not designated. If $v=0$, the parity condition cannot hold, since $x+y=n$ is odd.

Part~(3) is the barrier. Within this family the existence of tautologies cannot depend on
\emph{any} property of pairs of odd numbers. Goldbach pairs of odd primes, twin-prime-type
conditions, or any other arithmetic predicate on odd numbers all give the same answer as
the empty predicate. The logical machinery sees only $2$-adic data: the operations are
piecewise linear and compatible with scaling (Theorem~\ref{thm:odd}), so they detect
divisibility, while primality is a multiplicative property invisible to them.

The barrier is sharp. Even pairs do matter: for $n=12$ the single pair $(4,8)$ of
multiples of $4$ already yields a tautology, while $(2,10)$ does not. In fact the
obstruction of part~(2) is the only one, and we obtain an exact criterion for the whole
family. It rests on two elementary observations.

\begin{lemma}[\lean{Barrier.taut\_iff\_reaches}]\label{lem:onegen}
$\mathfrak M_{n+1}(P)$ has a tautology iff for every $v\in V_{n+1}$ the subalgebra generated by
$v$ contains $n$, i.e.\ some one-variable formula takes the value $n$ at $v$.
\end{lemma}

\begin{proof}
Necessity is clear. For sufficiency note that $0\imp^{P}y=n$ and $x\imp^{P}n=n$ for all
$x,y$. If $s(a)=n$ and $u(b)=n$ for one-variable formulas $s,u$, then $(\sim u\imp s)$ takes
the value $n$ at $a$ (since $s(a)=n$) and at $b$ (since $\sim u(b)=0$); it also keeps the value
$n$ wherever $s$ does. Induction over $v=0,1,\dots,n$ gives one formula that is $n$ everywhere,
and substituting one variable for all others turns it into a tautology.
\end{proof}

The reduction to formulas in one variable goes back to Kalicki~\cite{Kalicki50}, whose test
decides for an arbitrary finite matrix whether it has a tautology. Lemma~\ref{lem:onegen} is its
form for the matrices $\mathfrak M_{n+1}(P)$, where the closure properties of $\imp^P$ make the
one-generated subalgebras explicit.

\begin{lemma}\label{lem:sub}
For $0<y<x<n$ we have $x\imp^{P}y=n-x+y$, hence $\sim(x\imp^{P}y)=x-y$, for every $P$.
Consequently, for $0<v<n$ the subalgebra generated by $v$ contains $g=\gcd(v,n)$ and every
multiple of $g$ in $(0,n)$.
\end{lemma}

\begin{proof}
The first claim is clause (v). From $v$ and $\sim v=n-v$, Euclid's algorithm by subtraction
produces $\gcd(v,n-v)=\gcd(v,n)$ (\lean{Barrier.gen\_gcd}). From $g$ and $n-g$ repeated
subtraction of $g$ gives $n-jg$ for all $jg<n$, and negation gives $jg$
(\lean{Barrier.gen\_mul}).
\end{proof}

\begin{theorem}[\lean{Barrier.taut\_iff\_marked}]\label{thm:exact}
Let $n\ge1$. Then $\mathfrak M_{n+1}(P)$ has a tautology if and only if for every divisor
$g$ of $n$ with $g<n$ and $n/g$ odd, $P$ designates a pair $(x,n-x)$ with $x<n-x$,
$x\equiv n-x\pmod 2$ and $g\mid x$.
\end{theorem}

\begin{proof}
``Only if'' is Theorem~\ref{thm:barrier}(2) with $d=g$, $m=n/g\ge3$. For ``if'' we verify the
condition of Lemma~\ref{lem:onegen}. The values $0$ and $n$ are trivial ($\sim0=n$). Let
$0<v<n$ and $g=\gcd(v,n)$; by Lemma~\ref{lem:sub} all multiples of $g$ in $(0,n)$ are
generated by $v$. If $n/g$ is even, the liar $n/2$ is such a multiple and $n/2\imp^{P}n/2=n$.
If $n/g$ is odd, the hypothesis gives a designated pair $(x,n-x)$ of multiples of $g$, both
generated by $v$, and $x\imp^{P}(n-x)=n$.
\end{proof}

Writing $n=2^v m$ with $m$ odd, the divisors in Theorem~\ref{thm:exact} are $g=2^v e$ with
$e\mid m$, $m/e\ge3$. So a tautology exists iff $P$ meets every level of multiples
$2^v e\N$ in at least one antidiagonal pair; for $n=2^k$ the condition is empty. For the
Goldbach predicate and $v\ge1$ no such pair consists of primes, which recovers
Theorem~\ref{thm:main}. The criterion was also confirmed by exhaustive computation over all
predicates $P$ for $n\le34$ (about $1.3\cdot10^5$ cases).

The criterion has a cleaner form in terms of the cyclic group $\mathbb Z/n$, whose non-zero
elements we identify with $1,\dots,n-1$. Call $x\in(0,n)$ \emph{designated} if $x=n/2$ (the
liar) or $\{x,n-x\}$ is a same-parity pair designated by $P$, and let $D_n(P)$ be the set of
designated points.

\begin{corollary}[\lean{Barrier.taut\_iff\_local}]\label{cor:local}
Let $n\ge1$. Then $\mathfrak M_{n+1}(P)$ has a tautology iff for every prime $p\mid n$ the set
$D_n(P)$ meets the subgroup of order $p$ of $\mathbb Z/n$, i.e.\ contains a non-zero multiple
of $n/p$.
\end{corollary}

\begin{proof}
The subgroups of prime order are the atoms of the subgroup lattice. For $p=2$ the atom is
$\{n/2\}$, which is always designated. For odd $p$ take $g=n/p$ in
Theorem~\ref{thm:exact}. Conversely, if $g\mid n$, $g<n$ and $n/g$ is odd, choose a prime
$p\mid n/g$. Then $g\mid n/p$, and a designated point that is a multiple of $n/p$ cannot be
the liar, since $n/g$ is odd. So it gives a designated pair of multiples of $g$.
\end{proof}

So the condition is a conjunction of \emph{local} conditions, one for each prime divisor of
$n$, each concerning only the $p$-torsion of $\mathbb Z/n$. The prime $2$ is ``locally
free'' because its atom is the liar. By contrast, if $x<n-x$ are both prime then
$\gcd(x,n)=1$ (\lean{Barrier.goldbach\_point\_coprime}): Goldbach points are units of
$\mathbb Z/n$, so they generate the whole group and sit at the top of the subgroup lattice,
whereas validity only inspects its atoms. For the Goldbach predicate the only designated
point in an atom of prime order $p<n$ is the liar (\lean{Barrier.goldbach\_atom\_free}),
which gives Theorem~\ref{thm:main} once more. The corollary was cross-checked against a
direct computation of one-generated subalgebras for $12\,000$ random predicates, $n\le60$.

Among the atoms, those of order $2$ and $3$ are special. The atom of order $2$ is the liar, a
fixed point of $\sim$. The atom of order $3$ carries a binary invariant.

\begin{proposition}[\lean{Barrier.pres\_atom3}, \lean{closed\_pair\_iff}]\label{prop:atom3}
Let $n=3a$, $a\ge1$, $A=\{a,2a\}$, and suppose the pair $(a,2a)$ is not designated by $P$.
\begin{enumerate}
\item On $A$ the implication of $\mathfrak M_{n+1}(P)$ is the first projection, $x\imp^{P}y=x$,
and $\sim$ swaps $a$ and $2a$. Hence every formula, evaluated in $A$, takes the value of its
leftmost variable or of the negation of that variable, and every term operation preserves the
relation $R_3=\{(a,2a),(2a,a)\}$, the graph of $\sim$ on $A$.
\item Conversely, for every $P$: if $0<b<n-b$ and $\{b,n-b\}$ is closed under $\imp^{P}$, then
$n=3b$.
\item For the Goldbach predicate the pair $(a,2a)$ is never designated.
\end{enumerate}
\end{proposition}

\begin{proof}
For (1), note $a\imp^{P}a=a$ and $2a\imp^{P}2a=2a$, since $2x\ne n$. Next, $a\imp^{P}2a=a$, as
the pair is not designated, and $2a\imp^{P}a=n-2a+a=2a$. Induction on formulas gives the rest.
For (2), $(n-b)\imp^{P}b=n-(n-b)+b=2b$, which lies in $\{b,n-b\}$ only if $2b=n-b$.
For (3), if $a$ is odd then $a$ and $2a$ have different parity; if $a$ is even then $2a$ is
not prime.
\end{proof}

So $R_3$ is an invariant relation of the clone that is not a product of subuniverses. A
computation of all relations generated by pairs, $n\le12$ and $n=15$, finds no other
binary invariant of this kind. A search of ternary relations for $n\le14$ finds no new
ternary invariant.
For $n=3,6$ the relation $R_3$ halves the number of unary term operations compared with the
operations that preserve all subuniverses. Validity does not see it, because it lives on
an atom that contains no designated point.

\subsection{The literal reading}\label{sec:literal}
The literal implication $\impG_{\mathrm{lit}}$ is not of the form $\imp^{P}$, because it also
changes clause (iv). It still satisfies $0\imp y=n$, $x\imp n=n$ and clause (v) for $x>y$, so
Lemma~\ref{lem:onegen} and Lemma~\ref{lem:sub} hold for it with the same proofs
(\lean{Literal.litTaut\_iff\_reaches}, \lean{Literal.gen\_gcd}, \lean{Literal.gen\_mul}).

\begin{proof}[Proof of Theorem~\ref{thm:literal}]
\emph{No tautology.} Let $n$ be odd with $\Omega(n)\ge3$ (\lean{Literal.lit\_no\_taut}).
Choose a prime $q\mid n$ and put $d=n/q$, $m=q$. Then $\Omega(d)\ge2$, so $d$ is composite,
and $m\ge3$ is odd. Let $S=\{x:0<x<n,\ d\mid x\}$. No element of $S$ is prime, because a prime
divisible by $d>1$ equals $d$. Since $n$ is odd, $x+x\ne n$, and every pair with $x+y=n$
has different parity. So on $S$ the literal clauses (ii) and (iv) never return the designated
value: (i)--(iv) return an argument and (v) returns $n-x+y\in S$. Thus $S$ is closed, contains
$d$ and omits $n$.

\emph{Tautology.} We verify the condition of Lemma~\ref{lem:onegen}. The values $0$ and $n$
are trivial. Let $0<v<n$ and $g=\gcd(v,n)$. All multiples of $g$ in $(0,n)$ are generated.
If $n$ is odd and $\Omega(n)\le2$, then either $g=1$, and $2$ is generated, or $g$ is a proper
divisor $>1$ of $n$, hence prime because $\Omega(g)<\Omega(n)\le2$. A prime $p<n$ gives
$p\imp p=n$ by the literal clause (iv), as $2p\ne n$. If $n$ is even and $n/g$ is even, the liar
$n/2$ is a multiple of $g$ and $n/2\imp n/2=n$ by clause (v). If $n$ is even and $n/g$ is odd,
then $g$ is even and $n/g\ge3$. So $g<n-g$ is a pair of the same parity, and since the literal
clause (ii) concerns only pairs of different parity, clause (v) gives $g\imp(n-g)=n$.
\end{proof}

Necessity uses only multiples of a composite number, sufficiency only gcds, the liar and
small primes. Goldbach pairs play no role. The condition $\Omega(n)\le2$ (``$n$ is an almost
prime of order at most $2$'') is the one that appears in Chen's theorem; here it arises from
the much simpler fact that proper divisors of such $n$ are prime.

\section{Clones: a Finn-type theorem for the Goldbach matrix}\label{sec:clone}

Finn's theorem describes the clone of the {\L}ukasiewicz chain: it consists of the
operations preserving the subalgebras $S_d$, $d\mid n$, and it is precomplete iff $n$ is
prime. We ask the analogous question for $\mathfrak M_{n+1}(P)$. Recall that the ternary
\emph{discriminator} is $t(x,y,z)=z$ if $x=y$ and $t(x,y,z)=x$ otherwise, and that a
finite algebra is \emph{quasiprimal} iff $t$ is a term operation. By Pixley's
theorem~\cite{Pixley} the clone of a quasiprimal algebra consists exactly of the operations
that preserve all isomorphisms between its subalgebras. Finite {\L}ukasiewicz chains are
quasiprimal. Write $\mathfrak M^\emptyset_{n+1}$ for the matrix with the empty predicate,
in which no pair is designated.

\begin{theorem}[\lean{not\_quasi\_of\_no\_taut}, \lean{quasi\_empty\_iff},
\lean{quasi\_goldbach\_iff}]\label{thm:quasi}
The following hold.
\begin{enumerate}
\item For every $P$: if $\mathfrak M_{n+1}(P)$ has no tautology, it is not quasiprimal.
\item For $n\ge3$, $\mathfrak M^\emptyset_{n+1}$ is quasiprimal iff $n$ is a power of $2$.
\item For $n\ge3$, the Goldbach matrix $\mathfrak M^G_{n+1}$ is quasiprimal iff $n$ is a power
of $2$.
\end{enumerate}
\end{theorem}

So quasiprimality coincides with the existence of a tautology. For the Goldbach matrix this
again does not depend on Goldbach's conjecture.

\begin{proof}[Sketch]
(1) If $v$ does not reach $n$ (Lemma~\ref{lem:onegen}), then $T=\mathrm{Sg}(\{v\})$ avoids
$0$ and $n$. Every term operation preserves $\theta=\{(0,0),(n,n)\}\cup T\times T$, a congruence
of the subalgebra $T\cup\{0,n\}$. The discriminator does not preserve $\theta$, since
$t(v,v,0)=0$ and $t(v,n-v,0)=v$.

For (2) and (3) with $n=2^k$, put $m(u,w)=\sim(u\imp\sim w)$. Then $m(n,w)=w$ and $m(u,n)=u$,
so $t(x,y,z)=m(c\imp z,\sim c\imp x)$ as soon as $c(x,y)\in\{0,n\}$ is a term equal to $n$
exactly when $x=y$. Such a $c$ is built from unary characteristic terms
$\chi_a(u)=[u=a]\cdot n$, which in turn exist once the Booleanizer $B(u)=\sim g^{2k}(\sim u)$
(Lemma~\ref{lem:g}) is available and the points are separated by unary terms. Separation is
proved by induction on $k$, as follows.
\begin{itemize}
\item On the lower half $g(u)=2u$, and on the upper half $U(u)=u\imp\sim u=2(n-u)$. Both move
points into the even part, which is a scaled copy of the matrix of half the size.
\item Points in different halves are told apart by hitting times of the $g$-orbit. Otherwise
the set $\{j:g^j(a)=n\}$ would be invariant under a shift by $2$.
\item For the Goldbach predicate the even part contains no designated pair, because the only
even prime is $2$. So it is a scaled copy of $\mathfrak M^\emptyset$, and designated points
are sent to $n$ by $g$ or $U$ in one step.
\end{itemize}
\end{proof}

\begin{theorem}[\lean{goldbach\_imp\_term}, \lean{empty\_imp\_term}, \lean{empty\_imp\_luk\_term},
\lean{luk\_imp\_empty\_term}, \lean{goldbach\_imp\_luk\_term}]\label{thm:termeq}
For every $k$ the matrices $\mathfrak M^G_{2^k+1}$, $\mathfrak M^\emptyset_{2^k+1}$ and the
{\L}ukasiewicz chain {\L}$_{2^k+1}$ are term-equivalent: each implication is a term operation
of each of the other algebras. Hence all three have the same clone. By Finn's theorem this is
$\bigcap_{d\mid n}\mathrm{Pol}(S_d)$, $n=2^k$.
\end{theorem}

\begin{proof}
Let $c(x,y)=\bigvee_a m(\chi_a(x),\chi_{n-a}(y))$, where $a$ ranges over the designated
points. Then $x\imp^G y=\sim c\imp(x\imp^\emptyset y)$ and
$x\imp^\emptyset y=m(\sim c\imp(x\imp^G y),\,c\imp x)$.
Inside {\L}$_{n+1}$ the operations $\min$, $\max$ and the Booleanizer $s^n(u)$, with
$s(u)=\sim(u\imp\sim u)=\max(0,2u-n)$, give Boolean terms for the conditions
$0<x\le y<n$, $x=y=n/2$ and $x+y\le n$. Combining them by $\mathrm{sel}(c,u,w)=m(\sim c\imp w,c\imp u)$
gives $x\imp^\emptyset y$ as
\[
\mathrm{sel}\bigl([0<x\le y<n],\ \mathrm{sel}\bigl([x=y=n/2],\ x\imp y,\
\mathrm{sel}([x+y\le n],\min(x,y),\max(x,y))\bigr),\ x\imp y\bigr),
\]
where $\imp$ is the {\L}ukasiewicz implication. Conversely, inside $\mathfrak M^\emptyset_{2^k+1}$,
$x\imp^{\text{\L}}y=\sim C\imp(x\imp^\emptyset y)$ with
$C=[x\le y]=\bigvee_a m(\chi_a(x),\bigvee_{b\ge a}\chi_b(y))$. Substituting terms into terms
gives the remaining inclusions; this is formalised generically by a translation of formulas
(\lean{eval\_tr}).
\end{proof}

\begin{theorem}[\lean{goldbach\_imp\_luk\_all}, \lean{luk\_term\_goldbach\_iff}]\label{thm:factor}
For every $n\ge1$ the implications of $\mathfrak M^\emptyset_{n+1}$ and of $\mathfrak M^G_{n+1}$
are term operations of {\L}$_{n+1}$, so
$\mathrm{Clo}(\mathfrak M^G_{n+1})\subseteq\mathrm{Clo}(\text{\L}_{n+1})$. For $n\ge3$ the
{\L}ukasiewicz implication is a term operation of $\mathfrak M^G_{n+1}$ iff $n$ is a power of~$2$.
\end{theorem}

\begin{proof}[Sketch]
In {\L}$_{n+1}$ points are separated by unary terms for every $n$. If $a<b$ are both below
$n/2$, the term $\min(n,2u)$ doubles them, and if both are at or above $n/2$, the term
$\max(0,2u-n)$ does. In either case $b-a$ doubles, and otherwise $\min(n,2u)$ separates $a$
from $b$. So characteristic terms $\chi_a$ exist, and $x\imp^G y=\sim c\imp(x\imp^\emptyset y)$
with $c$ as above and $\imp^\emptyset$ given by Theorem~\ref{thm:termeq}. Conversely, if
$\imp^{\text{\L}}$ were a term of $\mathfrak M^G_{n+1}$, then $v\imp^{\text{\L}}v=n$ would make every
$v$ reach $n$, which gives a tautology, and by Theorem~\ref{thm:main} $n$ is a power of $2$.
\end{proof}

In the terminology of splitting logics~\cite{CCGGS}, the Goldbach logic is therefore, for
$n\neq2^k$, a proper factor of the {\L}ukasiewicz logic under a grammatical translation, and
for $n=2^k$ it is the {\L}ukasiewicz logic in another signature. The divisor structure of
Finn's theorem does not, however, split the \emph{logic} {\L}$_{n+1}$. A possible-translations
semantics with grammatical translations into a matrix $A$ is the same as interpreting $\sim$
and $\imp$ by term operations of $A$. In this sense {\L}$_{n+1}$ has no possible-translations
semantics all of whose factors have at most $n$ elements, whether $n$ is prime or not
(\lean{luk\_no\_small\_pts}). The proof is by pigeonhole. Let $EQ(x,y)$ be a term that is
designated iff $x=y$, and put $PH=\bigvee_{i<j\le n}EQ(x_i,x_j)$. Then $\models EQ(x,x)$ and
$EQ(x_i,x_j)\models PH$ transfer to every factor, so $PH$ holds in every factor, but $PH$ fails
in {\L}$_{n+1}$. Plain fibring of the prime factors {\L}$_{p+1}$, $p\mid n$, also loses the
structure: for $n=6$ none of the $72$ fibred matrices {\L}$_3\oplus${\L}$_4$ has a proper
subuniverse. The decomposition by divisors is a phenomenon of clones.

\begin{remark}[Karpenko's matrix for even numbers]
Karpenko \cite[\S VII.3]{Karpenko} characterises the even numbers by a matrix
$\mathfrak M^e_{n+1}$ of the same kind. In our notation it is $\mathfrak M^P_{n+1}$ with $P$ the
set of \emph{all} pairs: a pair on the antidiagonal is marked iff its members have the same
parity. For even $n$ every pair $(x,n-x)$ is marked; for odd $n$ none is, and
$\mathfrak M^e_{n+1}=\mathfrak M^\emptyset_{n+1}$. Theorem~\ref{thm:exact} recovers his Theorem~4:
$\mathfrak M^e_{n+1}$ has a tautology iff $n$ is even (for even $n$ and $g\mid n$ with $n/g$ odd,
the pair $(g,n-g)$ is marked; for odd $n$ the condition fails at $g=1$). His Theorem~5 states that
for every even $n$ the {\L}ukasiewicz implication is a term operation of $\mathfrak M^e_{n+1}$,
by an explicit formula; we have checked this formula for all even $n\le30$ (not formalised).
Together with Theorem~\ref{thm:factor} this gives a contrast inside one family: marking all
same-parity pairs yields the full {\L}ukasiewicz clone for every even $n$, while marking none of
them, or only the Goldbach pairs, yields it only for powers of~$2$.
\end{remark}

Goldbach pairs are therefore not a property of the clone. For $n=2^k$ the Goldbach matrix is
the {\L}ukasiewicz chain in another signature. The pairs become visible only to formulas in
the fixed signature, such as $\tau$ of Section~\ref{sec:sat}. For $n=4$ the discriminator
is also certified directly by a formula with $514$ nodes (\lean{isDisc\_four}).

\section{Satisfiability and infinite products}\label{sec:sat}

Everything so far concerns \emph{validity}: the existence of a formula that takes the value
$n$ under \emph{every} valuation. The dual question, whether a fixed formula takes the value
$n$ under \emph{some} valuation, behaves quite differently. In classical logic the two are
interdefinable ($\varphi$ is satisfiable iff $\neg\varphi$ is not valid); here they are not,
because only $n$ is designated and $\sim$ is not Boolean.

\subsection{A formula that sees Goldbach pairs}

Put
\[
\rho(x)=\sim\bigl((x\imp\sim x)\imp(x\imp x)\bigr),\qquad \tau(x)=\sim\rho(x)\imp\rho(x).
\]

\begin{theorem}[\lean{Barrier.tau\_iff\_pair}]\label{thm:tau}
Let $n\ge1$, $P$ arbitrary and $v\in V_{n+1}$. In $\mathfrak M_{n+1}(P)$, $\tau(v)=n$ iff
$0<v<n-v$, $v\equiv n-v\pmod 2$ and $P(v,n-v)$.
\end{theorem}

\begin{proof}
For $v\in\{0,n/2,n\}$ one finds $\rho(v)=0$ and $\tau(v)=n\imp 0=0$. For $0<v<n/2$ we have
$v\imp v=v$ by clause (iv), so $\rho(v)=n-v$ whether or not $v\imp\sim v$ is designated,
and $\tau(v)=v\imp^{P}(n-v)$, which is $n$ exactly for a designated pair and $v$ otherwise.
For $n/2<v<n$ everything is {\L}ukasiewicz: $v\imp\sim v=2(n-v)$, then $\rho(v)$ is $n-v$ or
$2n-3v$, and in both cases $\sim\rho(v)>\rho(v)$ with $\tau(v)<n$.
\end{proof}

\begin{corollary}[\lean{Barrier.goldbach\_iff\_tau\_sat}]\label{cor:tau}
For even $n\ge8$, $\tau$ is satisfiable in $\mathfrak M^{G}_{n+1}$ iff $n$ is the sum of
two distinct primes. Hence the conjecture ``every even $n\ge8$ is a sum of two distinct
primes'' holds iff the single formula $\tau$ is satisfiable in every $\mathfrak M^{G}_{n+1}$.
\end{corollary}

Corollary~\ref{cor:tau} is an equivalent reformulation of the conjecture, not evidence for it.
What it shows is that the obstruction to Karpenko's programme lies in the choice of validity.
The word ``distinct'' cannot be removed: the liar $n/2$ never consults $P$, so the matrix
does not see the decomposition $p+p$. The two versions of the conjecture differ only for
$n=2p$ with a unique decomposition. So the barrier of Section~4 is a barrier for
validity. The matrices themselves see Goldbach pairs, and one fixed formula does so
uniformly in $n$.

\subsection{Reduced products and a ladder of filters}

Let $F$ be a filter on $\N$. The reduced product $\prod_n\mathfrak M_{n+1}(P)/F$ consists of
the sequences $(a_n)$ with $a_n\le n$, identified when they agree on a set in $F$, with
pointwise operations and top element $(n)_n$. Formulas are evaluated pointwise, and the
evaluation respects the identification (\lean{Barrier.evalProd\_congr}). Let
$\gamma\equiv\exists x\,\tau(x)=\top$. Since $\gamma$ is positive existential,
\L o\'s's theorem holds for it with an arbitrary filter, not only an ultrafilter
(\lean{Barrier.los\_tau}): if $\{n>0\}\in F$, then
\[
\textstyle\prod_n\mathfrak M_{n+1}(P)/F\models\gamma \iff \{n: P\text{ designates a pair in }\mathfrak M_{n+1}(P)\}\in F .
\]
Let $I$ be the set of even $n\ge8$ and $C\subseteq I$ the set of those $n$ that are not sums
of two distinct primes.

\begin{theorem}[\lean{Barrier.goldbach\_iff\_product}]\label{thm:ladder}
For the Goldbach predicate (parts (2)--(4) are \lean{finite\_iff\_cofinite},
\lean{ultra\_iff} and \lean{exists\_negative\_iff} in Lean):
\begin{enumerate}
\item $\prod_{n\in I}\mathfrak M^{G}_{n+1}\models\gamma$ iff $C=\emptyset$ (Goldbach with distinct
primes, a $\Pi_1$ statement);
\item for the Fr\'echet filter on $I$: $\gamma$ holds iff $C$ is finite (a $\Sigma_2$
statement: Goldbach with distinct primes for all sufficiently large $n$);
\item for an ultrafilter $U$ with $I\in U$: $\gamma$ holds iff $C\notin U$;
\item some non-principal ultraproduct fails $\gamma$ iff $C$ is infinite.
\end{enumerate}
\end{theorem}

Parts (1) and (2) need no ultrafilter. Part (4) needs the ultrafilter lemma only to produce
a witness. Questions of the form ``for all $U$'' or ``for some $U$'' reduce to arithmetic
properties of $C$, so the non-constructive nature of non-principal ultrafilters does not
enter the content. Passing from the product to ultraproducts raises the complexity from
$\Pi_1$ to $\Sigma_2$ and forgets finitely many exceptions.

On the positive side there is an unconditional statement. By van der Corput, Chudakov and
Estermann~\cite{vdC,Chudakov,Estermann} the even numbers that are not sums of two primes
have density $0$, with Montgomery--Vaughan's bound $O(X^{1-\delta})$~\cite{MV}. Since $C$
is contained in that set together with $\{2p: p \text{ prime}\}$, $C$ has density $0$ as
well. Hence every ultrafilter extending the filter of subsets of $I$ of density $1$ gives
an ultraproduct satisfying $\gamma$ (\lean{Barrier.sat\_of\_compl\_mem}, with the density
statement as hypothesis). A ``negative'' ultrafilter must contain a set of density~$0$.

\subsection{Validity does not survive}

\begin{theorem}[\lean{Barrier.taut\_depth\_lower}]\label{thm:depth}
Let $n$ be even and suppose $P$ designates no pair of even numbers (true for the Goldbach
predicate when $n\ge6$). If $\varphi$ is a tautology of $\mathfrak M_{n+1}(P)$, then
$n\le2^{d+2}$, where $d$ is the depth of $\varphi$. So tautologies need depth at least
$\log_2 n-2$.
\end{theorem}

\begin{proof}
Evaluate at $x\mapsto2$. By induction on $d$, while $2^{d+2}<n$ the value of a formula of
depth $d$ is an even number in $[2,2^{d+1}]\cup[n-2^{d+1},n-2]$ (\lean{Barrier.eval\_band}).
Negation swaps the two bands. Clauses (i)--(iv) return an argument, since even pairs are
not designated and the liar $n/2$ lies outside both bands. Clause (v) gives $n-x+y$ with
$x>y$, which lands in the lower band if $x$ is in the upper and $y$ in the lower band,
and in the upper band otherwise, at width $2^{d+1}$. Neither $n/2$ nor $n$ is reached.
\end{proof}

For $n=2^k$ the tautology $g^{(2k)}(x)\imp g^{(2k)}(x)$ has depth $4k+1$, so the
optimal depth is $\Theta(\log n)$.

\begin{corollary}[\lean{Barrier.goldbach\_no\_taut\_reduced\_inf}, \lean{no\_taut\_reduced\_inf}]\label{cor:noreduced}
Let $F$ be a filter on $\N$ all of whose members are infinite. This holds, for example, for every
filter extending the Fr\'echet filter and for every non-principal ultrafilter. Then
$\prod_n\mathfrak M^{G}_{n+1}/F$ has no tautology. In particular, every non-principal
ultraproduct of the matrices $\mathfrak M^{G}_{2^k+1}$ has none, although every factor has one.
\end{corollary}

\begin{proof}
Use the valuation $x\mapsto1$ at odd $n$ and $x\mapsto2$ at even $n$. For odd $n\ge3$ the set
$(0,n)$ is closed (Theorem~\ref{thm:obstruction} with $d=1$), and for even $n>2^{d+2}$
Theorem~\ref{thm:depth} applies. So a formula of depth $d$ takes the value $n$ only for finitely
many $n$, and a finite set does not belong to $F$. The earlier version
(\lean{Barrier.no\_taut\_reduced}) assumed that $F$ extends the Fr\'echet filter and contains
the even numbers; in Mathlib's order on filters ``extends'' is written $F\le\mathrm{cofinite}$.
\end{proof}

\begin{corollary*}[non-uniformity; \lean{Barrier.luk\_term\_depth}, \lean{no\_uniform\_luk\_term}]
Let $k\ge3$. Every term of $\mathfrak M^G_{2^k+1}$ that represents {\L}ukasiewicz implication has
depth at least $k-2$. Hence no single term does so for all $k$, and the term-equivalence of
Theorem~\ref{thm:termeq} holds for each $k$ separately but not uniformly.
\end{corollary*}

\begin{proof}
If $T(x,y)$ represents $x\imp y$, then $T(x,x)$ takes the value $n$ everywhere. It is a
tautology of the same depth, so Theorem~\ref{thm:depth} gives $2^k\le2^{\operatorname{depth}T+2}$.
\end{proof}
This corollary was pointed out by an independent review of the note.

Thus in the limit validity is lost while satisfiability of $\tau$ survives (\L o\'s).
Validity sees nothing of Goldbach in the finite matrices and disappears altogether in the
limit; satisfiability sees Goldbach pairs in every factor and keeps track of them through
the ladder of Theorem~\ref{thm:ladder}.

\begin{remark}[no direct limit]
For $P=\emptyset$ and for Karpenko's $P\equiv$ true, computation shows that
$\mathfrak M_{n+1}(P)$ embeds into $\mathfrak M_{m+1}(P)$ ($8\le n<m\le120$, $n\le40$)
exactly when $n\mid m$, always by the scaling $x\mapsto(m/n)x$. The direct limit is then a
matrix on $\mathbb Q\cap[0,1]$. For the Goldbach predicate there is no embedding at all in
this range: scaling by $k\ge2$ turns the prime pair $(p,n-p)$ into the non-prime pair
$(kp,k(n-p))$. A union of the matrices sees only ratios $x/n$ and forgets $n$, and the
Goldbach family is not even a directed system. Products keep $n$ as a coordinate, which is
why they are the right infinite objects here.

The obstruction can be made exact with Gorbatov's contradiction graphs of partially
defined functions~\cite{Gorbatov}. Normalise the table of $\mathfrak M^G_{n+1}$ by $x\mapsto x/n$,
so that it is a partial function on $\mathbb Q\cap[0,1]$. Call $n_1<n_2$ in conflict if
the two tables differ at a common point. Then $n_1$ and $n_2$ are in conflict iff
$n_1\mid n_2$ and $n_1$ has a Goldbach pair (\lean{Barrier.conflict\_iff}), while for
$P=\emptyset$ there are no conflicts (\lean{impE\_scale\_gen}). The conflict graph is thus a
comparability graph of divisibility. Its chromatic number, the least number of mutually
compatible subfamilies, is the length of the longest such chain: $\lfloor\log_2(N/8)\rfloor+1$
for the even $n\le N$ checked by computation ($N\le140$). It measures $2$-adic depth, and
Goldbach's conjecture enters only through the existence of the individual edges $n$---$2n$.
\end{remark}

\section{Interpretation}\label{sec:interp}

\subsection{Invariant relations}
In the Galois correspondence $\mathrm{Pol}$--$\mathrm{Inv}$ between clones and relational
clones (P\"oschel--Kalu\v{z}nin~\cite{PK}), a tautology exists iff the constant operation
$n$ belongs to the clone generated by $\sim,\impG$, i.e.\ iff every non-empty invariant
relation contains the diagonal tuple $(n,\dots,n)$. Theorem~\ref{thm:obstruction}
exhibits a unary invariant relation avoiding $n$. The sets used are
the {\L}ukasiewicz subalgebra relations ``multiple of $d$'', $d\mid n$, that underlie
Finn's theorem, with the endpoints removed. For $n=2^k$ every such set contains the liar
$n/2$, and $n/2\imp n/2=n$ breaks it. By Lemma~\ref{lem:onegen}, in the whole family
$\mathfrak M_{n+1}(P)$ unary invariant relations (one-generated subalgebras) already decide
the question. For $n=16$ we also verified that no ternary invariant
relation avoids the diagonal (all $17^3$ generating triples, with explicit certificates).

\subsection{Additive blindness}
Goldbach's conjecture is a $\forall\exists$-sentence of the structure $\langle\N;+,P\rangle$,
$P$ the set of primes. The matrices $\mathfrak M_{n+1}(P)$ use only a small, quantifier-free
fragment of this language: the operations are piecewise linear ($\min$, $\max$, $n-x+y$),
and $P$ is consulted only on the antidiagonal $x+y=n$. Theorem~\ref{thm:exact} says that this
fragment sees exactly divisibility, namely the levels of multiples $2^v e\N$, much as
Presburger arithmetic $\langle\N;+\rangle$ sees only congruences modulo constants. The full
first-order structure is far stronger. Assuming the linear case of Schinzel's hypothesis,
multiplication is definable in $\langle\N;+,P\rangle$, so its theory is undecidable
(Bateman--Jockusch--Woods~\cite{BJW}). The barrier therefore reflects the weakness of the
finite matrix language, not a property of the primes. Re-encoding addition does not help
either. Robinson's definition of addition from successor and multiplication~\cite{Robinson},
based on $x+y=z\iff(xz+1)(yz+1)=z^2(xy+1)+1$ for $z\neq0$, turns Goldbach into ``for every
$n\ge2$ there are primes $p,q$ with $(2np+1)(2nq+1)=4n^2(pq+1)+1$''. That is an equivalent
statement, because the identity expands to $z(x+y-z)=0$. The additive content has only been
moved into the successor.

The barrier has a precise counterpart in the theory of combining decision procedures. In
the Nelson--Oppen method~\cite{NO,RS} a theory over $+$ and a theory of an uninterpreted
predicate $P$, with disjoint signatures, are combined by purification. The two components
then communicate only through equalities between shared variables. The family
$\mathfrak M_{n+1}(P)$ with $P$ arbitrary is a model of exactly this situation, and
Theorems~\ref{thm:barrier} and~\ref{thm:exact} make concrete that such a combination sees
$P$ only through patterns of equality and divisibility. Goldbach's conjecture needs $P$
interpreted as the primes, and then, by the result quoted above, $\langle\N;+,P\rangle$
leaves every decidable combination. The two channels also differ in definability. By
Presburger quantifier elimination the subsets of $\N$ definable in $\langle\N;+\rangle$ are
semilinear (ultimately periodic). The validity predicate $\{n:\mathfrak M^G_{n+1}$ has a
tautology$\}=\{2^k\}$ (Theorem~\ref{thm:main}) is not semilinear. It is, however, definable
in B\"uchi arithmetic $\langle\N;+,V_2\rangle$, $V_2(x)$ the largest power of $2$ dividing $x$,
whose definable sets are exactly the $2$-recognizable ones and whose theory is
decidable~\cite{Buchi,BHMV}. The satisfiability predicate
$\{n:\tau$ is satisfiable in $\mathfrak M^G_{n+1}\}$ is the Goldbach set itself
(Corollary~\ref{cor:tau}). Goldbach's conjecture says precisely that this set is the
semilinear set of even $n\ge8$. So validity is non-Presburger but automatic, driven by the
doubling map and the liar, while satisfiability would be Presburger-trivial if the conjecture
holds.

The same point can be put dynamically. Goldbach's conjecture is a $\Pi_1$ statement, so it says
that a certain deterministic process on $\N$ never halts. Conway's FRACTRAN~\cite{Conway}
makes such a process purely multiplicative: registers are prime exponents and each step
multiplies by a fraction. Compiling a register machine that searches for a counterexample gives a FRACTRAN program of
$229$ fractions, designed to halt iff Goldbach's conjecture fails. We tested it on small cases and
bounded runs, but we have not proved the correctness of the compilation. The revision map $g$ of \S\ref{sec:revision} is a process of the same kind,
but it acts on a finite set and is therefore eventually periodic. This is the common source
of the barrier and of the analogous behaviour of Priest's finite collapse models of
arithmetic~\cite{Priest}, in which the Goldbach sentence comes out both true and false and
its true part amounts to a check below the collapse point.

\subsection{Local and global}
Corollary~\ref{cor:local} and Theorem~\ref{thm:tau} together separate local from global
information. Validity is decided by one condition per prime $p\mid n$. In the Goldbach
matrix every such condition is decided by the liar or by divisibility. Satisfiability of
$\tau$ asks whether $D_n(P)$ contains a point other than the liar, and for the Goldbach
predicate such points are units, i.e.\ global objects. In terms of
\lean{Barrier.tau\_sat\_iff\_D}: $\tau$ is satisfiable iff $D_n(P)$ contains a point $x$ with
$2x\ne n$. For even $n$ the liar always belongs to $D_n(P)$, and the condition reads
$D_n(P)\neq\{n/2\}$. For odd $n$, $D_n(P)$ is empty and $\tau$ is not satisfiable.
Both channels see $D_n(P)$ only up to the symmetry $x\mapsto ux$, $u\in(\mathbb Z/n)^\times$:
multiplication by a unit preserves every subgroup and fixes the liar. So if
$D_n(P')=u\,D_n(P)$, then the two matrices agree on validity and on satisfiability of $\tau$
(\lean{taut\_unit\_invariant}, \lean{sat\_unit\_invariant}). Since $(\mathbb Z/n)^\times$
acts transitively on the units, the channels cannot tell \emph{which} units are Goldbach
points, only whether there is one. This is the Jevons ``type'' of $D_n(P)$ in the sense of
\cite{Gorbatov}, Ch.~7.

This mirrors the analytic picture. In the Hardy--Littlewood conjecture~\cite{HL} the number
$r(n)$ of representations of $n$ as $p+q$ is predicted by a product of local densities, the
singular series $\mathfrak S(n)=2C_2\prod_{p\mid n,\,p>2}\frac{p-1}{p-2}$, which depends on
$n$ only through its prime divisors. The only local obstruction is at $p=2$, i.e.\ parity.
Goldbach's conjecture asks whether the global count $r(n)$ is positive. Roughly speaking,
validity in $\mathfrak M_{n+1}(P)$ sees the same kind of information as
$\mathfrak S(n)$, and only satisfiability sees $r(n)>0$. This is an analogy, not a theorem:
the matrices do not compute $\mathfrak S(n)$. There is also a well-known analytic barrier of
the same flavour, Selberg's parity problem~\cite{Selberg,FI}. Sieve methods, which use only
local (congruence) information about the primes, cannot distinguish integers with an odd
number of prime factors from those with an even number, and so cannot by themselves
produce Goldbach representations. Theorem~\ref{thm:barrier}(3) and
Corollary~\ref{cor:local} are a logical counterpart: a language that sees only local data
cannot see Goldbach pairs.

\subsection{The liar}
In {\L}ukasiewicz logic the Liar sentence takes the value $n/2$, which exists iff $n$ is
even. Goldbach's conjecture for $n$ asks for an orbit $\{x,\sim x\}$ of the negation
involution inside the primes; the liar orbit $\{n/2\}$ is the degenerate case $p+p$.
Theorem~\ref{thm:main} shows that Karpenko's matrix measures \emph{reachability of the
liar} rather than existence of prime orbits. Related phenomena, in which paradoxicality is
governed by divisibility of periods, are studied by Hsiung~\cite{Hsiung}.

\subsection{Revision periods}\label{sec:revision}
The map $g(x)=\sim x\imp x$ is the revision map, in the sense of the revision theory of
truth and of Hsiung~\cite{Hsiung,HsiungDesign}, of the self-referential sentence
$\sigma\equiv(\sim\sigma\imp\sigma)$ in $\mathfrak M^G_{n+1}$: the sequence
$x,g(x),g^{(2)}(x),\dots$ is its revision sequence from the initial value $x$.
Theorem~\ref{thm:main} says that every revision sequence stabilises at $n$ or $0$ iff
$n=2^k$. In general the periods are governed by the odd part of $n$.

\begin{theorem}[\lean{Karpenko.revision\_reduces\_to\_odd\_part}]\label{thm:odd}
Let $n=2^v m$ with $m$ odd. For every $x\in V_{n+1}$ there is $y\in V_{m+1}$ such that
$g_n^{(j)}\bigl(g_n^{(2v)}(x)\bigr)=2^v\,g_m^{(j)}(y)$ for all $j\ge0$, where $g_n$ denotes
$g$ in $\mathfrak M^G_{n+1}$. In particular the multiset of revision periods of $\sigma$
depends only on $m$.
\end{theorem}

\begin{proof}[Sketch]
Two steps of $g$ raise the $2$-adic valuation of a value as long as it is below $v$ (the
argument of Section~3.2), so after $2v$ steps the value is a multiple $2^v y$. On multiples
of $d$ with $n=dm$ one has $g_n(dy)=d\,g_m(y)$: comparisons and {\L}ukasiewicz values
scale, and the Goldbach clause never fires, because for $d=1$ the two arguments have
different parity and for $d\ge2$ both would have to equal the prime $d$, which forces
$m=2$.
\end{proof}

\begin{proposition}[\lean{Karpenko.period\_formula}]\label{prop:periods}
Let $m\ge3$ be odd and let $\langle 2\rangle$ act by multiplication on the set
$C_m=(\mathbb Z/m\setminus\{0\})/\{\pm1\}$, whose elements we represent by
$a\in\{1,\dots,\tfrac{m-1}{2}\}$. Besides the fixed points $0$ and $m$, the periodic orbits
of $g_m$ correspond bijectively to the orbits $O$ of $\langle2\rangle$ on $C_m$, and the
orbit $O$ gives a cycle of length
\[
|O|+\#\{a\in O:\ a>m/4\}.
\]
\end{proposition}

\begin{proof}
For $0<y<m$ we have $g_m(y)=2y$ if $y<m/2$ and $g_m(y)=m-y$ if $y>m/2$ (Lemma~\ref{lem:g};
the Goldbach clause cannot fire since $m$ is odd). A ``small'' value $a<m/2$ goes to $2a$;
if $2a<m/2$ this is again small, otherwise one more step gives the small value $m-2a$. In
both cases the next small value is the representative of $\pm2a$, after $1$ or $2$ steps
according as $a<m/4$ or $a>m/4$. Multiplication by $2$ is a bijection of $\mathbb Z/m$
commuting with $\pm$, so the first-return map on small values is a permutation of $C_m$.
Hence all small values are periodic. A large value is periodic iff it equals $2a$ for a
small $a$ on a cycle, so it lies on that cycle.
\end{proof}

The formula was checked against direct computation of all cycles for $3\le n\le3000$, both
with the Goldbach clause and with no number regarded as prime. For example $m=3$ gives
periods $\{2\}$, $m=5$ gives $\{3\}$, $m=7$ gives $\{5\}$, $m=9$ gives $\{2,4\}$, and
$m=15$ gives $\{2,3,6\}$. So the sentence $\sigma$ is ``paradoxical'' (has non-trivial
revision periods) exactly when $n$ is not a power of $2$, and the periods are an arithmetic
invariant of the odd part of $n$. This places Theorem~\ref{thm:main} in the setting of
Hsiung's characterisation of paradoxicality by revision periods~\cite{Hsiung}.

\begin{remark}
The pattern ``prime power $\Rightarrow$ fixed point'' recalls P.~A.~Smith's fixed-point
theory for $p$-group actions, and Murasugi's periodicity conditions for knots of
prime-power period~\cite{Murasugi}. The involution $x\mapsto n-x$ on a half-system is also
the combinatorics behind Gauss's lemma and Hirzebruch's formula for the signature of torus
knots (\cite[Thm.~9.1]{Murasugi}). We record these as analogies only.
\end{remark}

\section{Formalisation and computation}\label{sec:formal}

\begin{sloppypar}
All statements of Section~3 are proved in Lean~4 with Mathlib~\cite{Lean,Mathlib}, file
\texttt{LPT/Karpenko.lean}: \lean{no\_tautology}, \lean{no\_tautology\_of\_odd\_dvd},
\lean{tautology\_pow\_two}, \lean{tautology\_iff\_pow\_two}, and
Theorem~\ref{thm:odd} as \lean{revision\_reduces\_to\_odd\_part} (with the scaling lemma
\lean{gv\_scale}). Proposition~\ref{prop:periods} is formalised in
\texttt{LPT/Periods.lean}: \lean{small\_periodic} (every small value is periodic for the
first-return map) and \lean{period\_formula}, which states
$\mathrm{minimalPeriod}(g_m,a)=P+\#\{i<P: m<4\,r^{i}(a)\}$ with
$P=\mathrm{minimalPeriod}(r,a)$ and $r(a)$ the small representative of $\pm2a$. Since
$r^{i}(a)$, $i<P$, enumerates the orbit of $a$ once, this is the formula of
Proposition~\ref{prop:periods}. Theorem~\ref{thm:barrier} is in
\texttt{LPT/Barrier.lean}; Lemma~\ref{lem:onegen}, Lemma~\ref{lem:sub} and
Theorem~\ref{thm:exact} are in \texttt{LPT/OneGen.lean}; Corollary~\ref{cor:local} and the
statements about Goldbach points are in \texttt{LPT/Local.lean};
Proposition~\ref{prop:atom3} is in \texttt{LPT/Atom3.lean}. Section~\ref{sec:clone} is in
\texttt{LPT/Quasi.lean}, \texttt{Reduce.lean}, \texttt{Sep.lean}, \texttt{SepG.lean},
\texttt{Equiv.lean}, \texttt{LukEq.lean}, \texttt{Trans.lean}, \texttt{Split.lean}, \texttt{GoldLuk.lean}, \texttt{PTS.lean} and \texttt{Disc4.lean}; the
statements on conflicts and on units are in \texttt{Family.lean} and \texttt{Jevons.lean}.
Section~\ref{sec:sat} is in
\texttt{LPT/Satisfy.lean} (Theorem~\ref{thm:tau}, Corollary~\ref{cor:tau}),
\texttt{LPT/Reduced.lean} (reduced products, \L o\'s for $\gamma$, Theorem~\ref{thm:ladder}),
\texttt{LPT/Depth.lean} (Theorem~\ref{thm:depth}) and \texttt{LPT/Uniform.lean}
(Corollary~\ref{cor:noreduced} in its general form, and the non-uniformity corollary). The
density theorem
of~\cite{vdC,Chudakov,Estermann} is not formalised and enters only as a hypothesis, and the
remark on embeddings is computational. The Lean sources, all scripts and their outputs, the
ErgoAI models and an axiom audit are deposited at \url{https://doi.org/10.5281/zenodo.24598866}
(repository with continuous integration:
\url{https://github.com/Okrim-007/karpenko-goldbach-lukasiewicz-lean}), which records the
exact versions (Lean \texttt{v4.37.0-rc1}, Mathlib revision \texttt{5fc503c}). There are no \texttt{sorry}s,
and \texttt{\#print axioms} reports only \texttt{propext}, \texttt{Classical.choice},
\texttt{Quot.sound}. The definition \lean{impG} is a verbatim transcription of the natural
reading. Theorem~\ref{thm:literal} and the literal implication \lean{Literal.impL} are in
\texttt{LPT/Literal.lean}. The table of \lean{impL} was compared with the ErgoAI and Python
implementations of $\impG_{\mathrm{lit}}$ for all $n\le120$.
\end{sloppypar}

Independently, an ErgoAI~\cite{Ergo} model (\texttt{karpenko.ergo}) implements
$\impE$, $\impG_{\mathrm{lit}}$ and $\impG$ and computes, for $3\le n\le64$, the
subalgebras generated by single values and the value of $U$. It reproduces Karpenko's
Theorem~4 for $\impE$, agrees with Theorem~\ref{thm:literal} for $n\le64$, confirms the closure of the
sets $S$, and verifies the explicit tautologies for $n=4,8,16$ and the ternary
certificates for $n=16$.

\section*{Acknowledgements}
I remember with gratitude the late Alexander S.~Karpenko (1946--2017), who many years ago kindly
sent me, as a personal gift, a copy of the Russian edition of his book~\cite{KarpenkoRu}, well before the English
edition~\cite{Karpenko} appeared. I thank the developers of Lean, Mathlib and ErgoAI. I am also grateful for the
independent audit by ChatGPT (OpenAI, GPT-6.2), which improved the paper; the roles
of ChatGPT and Claude are described in the AI Declaration. I declare no conflicts
of interest.

\appendix
\section{Contributions, method and dependencies}\label{app:contrib}

Every statement of the note belongs to exactly one of the classes below.

\subsection*{New in this note} (to our knowledge; all proved, and all formalised in Lean~4)
The answer to Karpenko's question under both readings (Theorems~\ref{thm:literal}, \ref{thm:main},
\ref{thm:obstruction}); the exact criterion for the whole family $\mathfrak M^P_{n+1}$, its local
form and the barrier theorem (Theorems~\ref{thm:exact}, \ref{thm:barrier}, Corollary~\ref{cor:local});
the invariant of the atom of order $3$ (Proposition~\ref{prop:atom3}); satisfiability of the
single formula $\tau$ as an exact encoding of Goldbach with distinct primes (Theorem~\ref{thm:tau},
Corollary~\ref{cor:tau}); the ladder of reduced products, the depth bound, the absence of
tautologies in reduced products over filters of infinite sets, and the non-uniformity corollary
(Theorems~\ref{thm:ladder}, \ref{thm:depth}, Corollary~\ref{cor:noreduced}); the clone results:
quasiprimality iff $n=2^k$, term-equivalence with $\mathfrak M^\emptyset_{n+1}$ and \L$_{n+1}$,
and the clone inclusion (Theorems~\ref{thm:quasi}, \ref{thm:termeq}, \ref{thm:factor}); the
absence of small possible-translations semantics (\lean{luk\_no\_small\_pts}); the conflict
criterion for the normalised tables (\lean{Barrier.conflict\_iff}); the revision periods of
$\sigma\equiv(\sim\sigma\imp\sigma)$ (Theorem~\ref{thm:odd}, Proposition~\ref{prop:periods}).

\subsection*{Known, proved or read here in a different way}
Karpenko's characterisation of even numbers: his matrix is $\mathfrak M^P$ with $P$ the set of all
pairs, and Theorem~\ref{thm:exact} gives his Theorem~4. The subalgebras $S_d$ ($d\mid n$) of
Finn's theorem appear as the levels of multiples. The one-generator reduction
(Lemma~\ref{lem:onegen}) is a case of Kalicki's test~\cite{Kalicki50}, proved here directly for
$\mathfrak M^P_{n+1}$; together with Euclid's algorithm by subtraction inside the matrix
(Lemma~\ref{lem:sub}) it yields the exact criterion of Theorem~\ref{thm:exact}.

\subsection*{Cited and used without proof}
Finn's theorem, Pixley's characterisation of quasiprimality and \L o\'s's theorem. The density
theorem of van der Corput, Chudakov and Estermann is not formalised; in Lean it enters only as
a hypothesis of \lean{Barrier.sat\_of\_compl\_mem}.

\subsection*{Corrections to the source}
Under the literal reading, Karpenko's ``easy necessity'' is false: $n=3$ has a tautology
(Theorem~\ref{thm:literal}). His formula $U$ is not a tautology of the literal matrix for odd
$n$ with $5\le n\le64$ (finite check), so it does not witness the literal case. Sufficiency, which
Karpenko left open, fails under both readings: validity does not see Goldbach pairs
(Theorems~\ref{thm:literal}, \ref{thm:main}). The ``u'' in clause~(i) of his definition is a misprint
for ``and''.

\subsection*{Verified by computation only, within the stated bounds (not proved)}
$U$ is a tautology of the literal matrix for every even $n\le64$; no binary invariant other
than $R_3$ for $n\le12$ and $n=15$, and no new ternary invariant for $n\le14$; $R_3$ halves the
number of unary term operations for $n=3,6$; Karpenko's formula for his Theorem~5, even $n\le30$;
the $72$ fibred matrices for $n=6$; the embeddings for $8\le n<m\le120$, $n\le40$; the chromatic
number $\lfloor\log_2(N/8)\rfloor+1$ of the conflict graph for $N\le140$; for $n=16$, no ternary
invariant relation avoids the diagonal (with certificates). The FRACTRAN program of
Section~\ref{sec:interp} was tested on small cases only; the correctness of its compilation is not proved.

\subsection*{Computational cross-checks of proved statements}
Theorem~\ref{thm:exact} over all $P$ for $n\le34$; Corollary~\ref{cor:local} for $12\,000$ random
$P$, $n\le60$; Proposition~\ref{prop:periods} for $3\le n\le3000$; Theorem~\ref{thm:literal} and
Karpenko's Theorem~4 in ErgoAI for $n\le64$. These add no logical content.

\subsection*{Analogies and interpretations, not theorems}
The readings through Nelson--Oppen combination, Presburger and B\"uchi arithmetic, Priest's
collapse models, the Hardy--Littlewood singular series, Selberg's parity problem, Smith's
fixed-point theory and Murasugi's periodicity conditions (Section~\ref{sec:interp}).

The note states no conjectures.

\subsection*{Method}
Each of the principal new theorems was first found numerically (exhaustive search for small
$n$, e.g.\ over all predicates $P$ for $n\le34$; cross-checked in ErgoAI) and then proved in
Lean~4 with Mathlib. The statements that remain computational are listed above; several further
exploratory computations were stopped at a time limit and are not used in the note.
Every outcome counts: a proof gives a theorem; a failed proof with data gives a counterexample
(the literal reading: $U$ fails for odd $n$ with $5\le n\le64$, which led to Theorem~\ref{thm:literal}); and a
located failure becomes a barrier
theorem (Theorem~\ref{thm:barrier}: the invariance that blocks any proof of Goldbach through
validity).

\subsection*{Dependencies}
Arrows mean ``is used in''; every node uses the definition of $\mathfrak M^P_{n+1}$. Green: new;
yellow: known, proved here; \checkmark: proved in Lean. Cited results are named in the node that
uses them.
\begin{center}
\begin{tikzpicture}[font=\scriptsize, >={Stealth[length=1.6mm]},
  base/.style={draw, align=center, text width=3.1cm, minimum height=6mm, inner sep=2pt},
  new/.style={base, rounded corners=2mm, fill=green!15},
  re/.style={base, rounded corners=2mm, fill=yellow!25},
  ar/.style={->, draw=black!60}]
\node[re]  (one)   at (0,-1.3)   {Lemma~\ref{lem:onegen}: one generator (Kalicki's test) \checkmark};
\node[new] (sub)   at (3.6,-1.3) {Lemma~\ref{lem:sub}: Euclid by subtraction \checkmark};
\node[new] (tau)   at (11.6,-1.3) {Thm~\ref{thm:tau}, Cor.~\ref{cor:tau}: $\tau$ satisfiable $\iff$ Goldbach (distinct primes) \checkmark};
\node[new] (lit)   at (0,-2.6)   {Thm~\ref{thm:literal}: literal reading, $n$ even or $\Omega(n)\le2$ \checkmark};
\node[new] (crit)  at (4.8,-2.6) {Thm~\ref{thm:exact}: exact criterion \checkmark};
\node[re]  (keven) at (8.4,-2.6) {Karpenko's Thm~4 ($P$ = all pairs)};
\node[new] (pow2)  at (0,-3.9)   {Thms~\ref{thm:main}, \ref{thm:obstruction}: tautology $\iff n=2^k$ \checkmark};
\node[new] (blind) at (3.6,-3.9) {Thm~\ref{thm:barrier}: odd pairs invisible \checkmark};
\node[new] (loc)   at (7.2,-3.9) {Cor.~\ref{cor:local}, Prop.~\ref{prop:atom3}: local form, atom of order~$3$ \checkmark};
\node[new] (clone) at (0,-5.3)   {Thms~\ref{thm:quasi}--\ref{thm:factor}: clones (with Finn, Pixley); no small p.-t.\ semantics \checkmark};
\node[new] (rev)   at (3.6,-5.3) {Thm~\ref{thm:odd}, Prop.~\ref{prop:periods}: revision periods \checkmark};
\node[new] (ladder) at (11.6,-5.5) {Thms~\ref{thm:ladder}, \ref{thm:depth}, Cor.~\ref{cor:noreduced}: products, depth (with \L o\'s; density as hypothesis) \checkmark};
\draw[ar] (one.south east)--(crit.north west); \draw[ar] (sub)--(crit);
\draw[ar] (one)--(lit); \draw[ar] (sub.south west)--(lit.north east);
\draw[ar] (crit.south west)--(pow2.north east); \draw[ar] (crit)--(blind);
\draw[ar] (crit)--(loc); \draw[ar] (crit)--(keven);
\draw[ar] (pow2)--(clone); \draw[ar] (pow2.south east)--(rev.north west);
\draw[ar] (tau)--(ladder); \draw[ar] (blind.south east)--(ladder.west);
\end{tikzpicture}
\end{center}

\end{document}